\documentclass[12pt,reqno]{amsart}
\usepackage[margin=1in]{geometry}
\usepackage{amssymb,amsmath,enumerate,amsthm}
\usepackage[all]{xy}
\usepackage{mathtools}
\usepackage{hyperref}
\usepackage{graphicx}
\usepackage{amssymb}
\usepackage{epstopdf}
\usepackage[table]{xcolor}

\makeatletter
\@namedef{subjclassname@2020}{\textup{2020} Mathematics Subject Classification}
\makeatother

\usepackage[utf8]{inputenc}

\usepackage{dsfont}

\usepackage{indentfirst}
\usepackage{latexsym}

\usepackage{tikz}
\usetikzlibrary{intersections,backgrounds}
\usetikzlibrary{decorations.markings}
\usepackage{url}

\usepackage{commath}
\usepackage{hyperref}
\usepackage{multirow}
\usepackage{xcolor}
\usepackage{breqn}
\usepackage{tikz}
\usetikzlibrary{matrix}

\input colordvi

\newtheorem{thm}[equation]{Theorem}

\newtheorem{lem}[equation]{Lemma}
\newtheorem{rem}[equation]{Remark}
\newtheorem{prop}[equation]{Proposition}

\newcommand{\D}{\Delta}

\newcommand{\rad}{\operatorname{rad}}

\newcommand{\GL}{\text{GL}}
\newcommand{\Gal}{\text{Gal}}

\newcommand{\Q}{\mathbb{Q}}
\newcommand{\OO}{\operatorname{O}}
\newcommand{\C}{\mathbb{C}}

\newcommand{\Z}{\mathbb{Z}}
\newcommand{\F}{\mathbb{F}}

\newcommand{\ket}[1]{|#1\rangle}

\let\originalleft\left
\let\originalright\right
\renewcommand{\left}{\mathopen{}\mathclose\bgroup\originalleft}
\renewcommand{\right}{\aftergroup\egroup\originalright}

\numberwithin{equation}{section}

\begin{document}

\title[The $L$-function as a one-way function]{The $L$-function as a one-way function: \\ arithmetic and quantum approaches}
\author{Eleni Agathocleous}
\address{Eleni Agathocleous, CaSToRC, The Cyprus Institute, Nicosia, Cyprus}
\email{e.agathocleous@cyi.ac.cy}
\author{Doyon Kim}
\address{Doyon Kim, Swiss Federal Technology Institute of Lausanne, Lausanne, Switzerland}
\email{doyon.kim@epfl.ch}
\author{Tian Wang}
\address{Tian Wang, Mathematical Planck Institute for Mathematics, Bonn, Germany}
\email{tianwmath@gmail.com}


\begin{abstract}
In 1997, Anshel and Goldfeld proposed the use of Fourier projections of $L$-functions of elliptic curves over $\mathbb{Q}$ as a one-way function and developed an inversion algorithm based on the Chinese remainder theorem. In this paper, we refine the number-theoretic and algorithmic aspects of their work,  study the number of Frobenius traces required to determine the isogeny class of an elliptic curve, and develop a quantum algorithm that significantly reduces the computational cost of inversion. Our algorithm does not run in polynomial time and to the best of our knowledge there is no existing algorithm that inverts this one-way function in quantum polynomial time, thereby suggesting that the construction of Anshel and Goldfeld could have potential applications in post-quantum cryptography.
\end{abstract}

\maketitle

\section{Introduction}
 The theory of $L$-functions plays a crucial role in number theory. These functions encode arithmetic information associated with a wide range of mathematical objects, including elliptic curves, modular forms, and Galois representations. Typically, an $L$-function is a Dirichlet series of the form \[
 L(s)=\sum_{n\geq 1} \frac{a_n}{n^s},
 \]
 where $a_n$ is called the $n$-th Dirichlet coefficient. 
 A classical problem in number theory is to determine an $L$-function from its first few Dirichlet coefficients. With a view toward cryptographic applications, a closely related computational problem is to find an efficient algorithm that recovers an $L$-function from the coefficients. This naturally leads to the question of whether the map associating an $L$-function with its initial coefficients can serve as a one-way function, that is, a function that is easy to compute but difficult to invert. Such functions play a fundamental
role in public-key cryptography, with classical
constructions based on the hardness of integer
factorization or the discrete logarithm problem. 

One-way functions are also closely related to pseudorandom number generators \cite{MR1247182}. The possibility of constructing pseudorandom number
generators using $L$-functions associated to elliptic
curves was considered by Anshel and Goldfeld
\cite{AnsGold}. More recently, the authors of~\cite{HuangUchi} reformulated the candidate one-way functions of Anshel and Goldfeld in a cryptographic framework and highlighted their potential applications in post-quantum cryptography.

To describe the arithmetic setting underlying these constructions, let $E/\Q$ be an elliptic curve represented by a short
Weierstrass equation \[E:y^2=x^3+ax+b,\]
where $a,b\in\Z$. Assume that $\gcd(a^3,b^2)$ is
$12$th-power-free, so that the discriminant is minimal
among integral short Weierstrass models in its
$\Q$-isomorphism class. There is an $L$-function $L_E(s)$ associated to $E$, defined by the Dirichlet series
\[L_E(s)=\sum_{n=1}^{\infty} a_E(n)  n^{-s}.\]
For a prime $p$ not dividing the discriminant $\D_E=-16(4a^3+27b^2)$, the coefficient $a_E(p)$ is the Frobenius trace of $E$, given by
\[
a_E(p)=p+1-\abs{E(\F_p)},
\]
whereas for primes of bad reduction, we have $a_E(p) \in \{0,\pm 1\}$. The coefficients $a_E(n)$ are multiplicative and satisfy recurrence relations at prime powers. Consequently, the values $a_E(p)$ at primes $p$ uniquely determine all the Dirichlet coefficients $a_E(n)$, and hence determine the full $L$-function of $E$.

In \cite{AnsGold}, Anshel and Goldfeld introduce a
general framework for constructing candidate one-way
functions from families of Dirichlet series in the
\emph{feasible Selberg class}. In the case of elliptic
curves, they consider the Fourier projection
\[
    L_E(s) \mapsto (a_E(m),a_E(m+1),\ldots,a_E(m+k))
\]
on the family of $L$-functions associated to elliptic
curves with $\Delta_{a,b}:=4a^3+27b^2\in[B,2B]$.
The corresponding inversion problem is to determine
whether a given finite sequence of integers is the
sequence of traces of an elliptic curve and, if so,
to construct such a curve. \par 
Anshel and Goldfeld give an algorithm
based on the Chinese remainder theorem. While the Fourier projection is efficiently computable, they conjecture
that its inversion is computationally hard. They further suggest
that the cryptographic security of their candidate one-way function might be superior to that of
functions based on factoring or discrete logarithms.

\subsection{Our contributions}

In this paper, we address two questions concerning
the cryptographic applications of $L$-functions
associated to elliptic curves:
\begin{enumerate}
    \item How many traces are needed to determine
    an elliptic curve uniquely up to isogeny?
    \item Can we construct a quantum algorithm for
    the inversion problem that improves upon the
    classical algorithm of Anshel and Goldfeld?
\end{enumerate}

In Section~\ref{sec:classical}, we follow the original
formulation of Anshel and Goldfeld, in which the Fourier projection consists of sufficiently long consecutive Dirichlet coefficients.
In Section~\ref{sec:quantum}, we adopt a formulation in terms of Frobenius traces:
\begin{equation}\label{eq:k-string}
(a(p_1),a(p_2),\ldots,a(p_k)),
\end{equation}
where $2=p_1<\cdots<p_k$ are consecutive primes.

\medskip
\noindent
We answer Question~(1) in Section~\ref{sec:preliminary}.
For non-CM elliptic curves, we recall the result of
\cite{MaWa2024}, which provides an explicit version of the
result of \cite{GoHo1993}. 
We then establish a new bound on the number of Frobenius
traces required to determine a CM elliptic curve up to isogeny in Theorem~\ref{CM-bound}.

We answer Question~(2) in the following two stages.

\medskip
\noindent
\textbf{Refinement of the classical algorithm.}
In Section~\ref{sec:classical}, we revisit the classical inversion
algorithm of Anshel and Goldfeld, which is based
on the Chinese remainder theorem.
We identify two issues concerning the primes of
bad reduction and the exceptional primes $2$ and $3$,
and give minor modifications to address these issues
without changing the asymptotic complexity of the
CRT construction. \par 
\medskip
\noindent
\textbf{Quantum algorithms for the inversion problem.}
In Section~\ref{sec:quantum}, we develop quantum algorithms for
recovering elliptic curves from their prescribed
traces. Exploiting the arithmetic structure of CM
elliptic curves, we obtain a quantum algorithm
with running time
\[
    O(B^{1/4}\operatorname{polylog} B)
\]
for the CM case. For general elliptic curves, under the hypotheses of
Proposition~\ref{prop:unique-ab}, we obtain in
Theorem~\ref{thm:main-ab} a quantum algorithm for
constructing a short Weierstrass model
$E:y^2=x^3+ax+b$ with the prescribed traces and
$\Delta_{a,b}\in[B,2B]$, with running time
\[
    \begin{cases}
    O(B^{5/12}\operatorname{polylog} B), & a\geq 0,\\
    O_\varepsilon(B^{1+\varepsilon}), & a<0,
    \end{cases}
\]
where the latter bound is conditional on the
$abc$ conjecture and  GRH for Dedekind zeta functions and symmetric power $L$-functions of elliptic curves. \footnote{Proofs of these conjectures obtained using artificial
intelligence were announced in December 2026. We continue to
treat them as hypotheses throughout this paper.}

\section{Number theoretic considerations and first results}\label{sec:preliminary}
For any elliptic curve $E:y^2=x^3+ax+b$ over $\Q$, recall that $N_E$ is the conductor of $E$, and $\D_E = -16(4a^{3}+27b^{2})$ is the discriminant of the model.  For $p\nmid N_E$, $a_E(p)$ is the Frobenius trace of $E$ over $\F_p$.  

\subsection{Bad primes for elliptic curves}
Let $E/\Q$ be an elliptic curve. The conductor $N_E$ of $E$ is defined as follows:
\begin{equation}\label{conductor}
N_{E} = \prod_p p^{v_p(N_E)}, \ v_p(N_E) = \begin{cases}
0 & p \text{ prime of good reduction of $E$}\\
1 & p \text{ prime of multiplicative reduction of $E$}\\
2 & p \text{ prime $\neq 2, 3$ and of additive reduction of $E$}\\
2+\delta_p & p = 2, 3 \text{ and of additive reduction of $E$},
\end{cases}
 \end{equation} 
 where $\delta_2 \leq 1$ and $\delta_3 \leq 3$. 
Note that our $k$-string \eqref{eq:k-string} might also contain values $a_E(p)$ at bad primes   $p\mid N_E$. For this reason, we also recall from \cite[p. 449]{Silverman2009} that
\[
a_E(p)=
\begin{cases}
1 & \text{ $p$ is a prime of split multiplicative reduction} \\
-1 & \text{ $p$ is a prime of non-split multiplicative reduction}\\
0 & \text{ $p$ is a prime of additive reduction}
\end{cases}.
\]
 Hence, if $p$ is a bad prime, then   $a_E(p)=\pm 1$ implies $p \|N_E$ and $a_E(p)=0$  implies  $p^{2}\mid N_E$. 
 
Next, recall that the Lang--Trotter Conjecture predicts the following: for any non-CM elliptic curve $E/\Q$ and a fixed  $t\in \Z$, or for any CM elliptic curve $E$ and $t\neq 0$, we have 
\begin{equation}\label{eq:L-TConjecture}
\pi_{E, t}(x):=\#\{p\leq x,  a_E(p)=t\} \sim C_{E,t} \frac{\sqrt{x}}{\log x},
\end{equation}
as $x\to\infty$. In the proof of Proposition~\ref{prop:unique-ab}, we need to have an explicit unconditional bound for $\pi_{E, t}(x)$. For this, we use the result of Rouse and Thorner \cite{RoTh2017}, proved using the recent work of Newton and Thorne \cite{NeJa2021} for the automorphy of symmetric power $L$-functions of elliptic curves.
\begin{thm}\label{thm:L-T bound} Let $E/\Q$ be a non-CM elliptic curve with conductor $N_E$. Let $\mu$ be a real number such that $0<\mu< 1$. Assume GRH for the symmetric power $L$-functions $L(s, \text{Sym}^k E)$ for all $k\geq 0$.
Then there exists an effectively computable constant  $c_0$,  depending only on $t$ such that
\[ \pi_{E, t}(x)\leq c_0x^{3/4}\frac{\log (N_E x)}{\log x}+\omega(N_E), 
\]
where $\omega(n)$ is the number of prime divisors of $n$.
\end{thm}
\begin{proof}
    Apply \cite[Theorem 1.3]{Thorner2021} at $x$ and $2x$ with \[
I_x=\{\theta\in[0,\pi]:|\cos\theta|\leq \frac{|t|}{2x^{1/2}}
\}.
    \]
    Since 
    \[
    \mu_{ST}(I_x)=\frac{2}{\pi}\int_{\left[-\frac{|t|}{2x^{1/2}}, \frac{|t|}{2x^{1/2}}\right]}\sqrt{1-t^2} \ dt \leq \frac{4}{\pi} \frac{|t|}{2x^{1/2}},
    \]
  the result follows. 
\end{proof}

\subsection{The number of traces that determine the elliptic curve}    
In \cite{GoHo1993}, Goldfeld and Hoffstein gave an upper bound for the number of initial primes $p$ that determine holomorphic Hecke newforms for $\Gamma_0(N_E)$. In particular, they proved that \cite[Remarks, p. 387]{GoHo1993}  for a non-CM elliptic curve $E/\Q$  of conductor $N_E>e^{15}$, the number of Fourier coefficients (i.e., $a_E(p)$) that determines $E$ is bounded by 
\[
16 (\log N_E)^2(\log\log N_E)^4,
\]
assuming the Generalized Riemann Hypothesis for all Rankin-Selberg zeta functions of elliptic curves. 
This bound was improved to $C(\log N_E)^2$ for some absolute constant $C$. However, the constant $C$ is not explicitly computed. 

In a recent paper \cite{MaWa2024}, Mayle and the third author proved under the Generalized Riemann Hypothesis for Dedekind zeta functions that  the number of Fourier coefficients, i.e. $a_E(p)$, that determines the non-CM elliptic  curve $E$ of conductor bounded by $N_E$, is  roughly $(\log N_E)^2$.
The precise formulation is as follows. 
\begin{thm} \label{thrm-qisog} 
\emph{\cite[Theorem 2]{MaWa2024}} Assume GRH for Dedekind zeta functions. Let $E_1/\Q$ and $E_2/\Q$ be elliptic curves without complex multiplication. Suppose that $E_1$ and $E_2$ are not $\Q$-isogenous. Then there exists a prime number $p$ of good reduction for $E_1$ and $E_2$ such that $a_{E_1}(p) \neq a_{E_2}(p)$ satisfying the inequality
\[p\leq (482 \log \rad(2N_{E_1}N_{E_2}) +2880)^2.
\]
\end{thm}

When we consider CM elliptic curves, a combination of results of \cite{ChSw2024} and \cite{Lo2022} yields the bound that we compute in Theorem~\ref{CM-bound} below. Before giving the proof, we recall some notation from the two papers mentioned above. 

Let $G:=\Gal(\overline{\Q}/\Q)$, $K$ be an imaginary quadratic field of discriminant $\Delta_K$, and $\mathcal{O}_{K, f}$ an order of $K$ of conductor $f$. For any prime $\ell$, the \textit{deviation group} $\delta(G)$ for  the $\ell$-adic Galois representation
\[
\rho_{E_1\times E_2, \ell}: \Gal(\overline{\Q}/\Q)\rightarrow \GL_2(\Z_\ell)\times_{\det} \GL_2(\Z_\ell)
\]
is the image of $\rho_{E_1\times E_2, \ell}$ inside $(M/\ell M)^\times$, where $M:=\Z_\ell [\text{Im} (\rho_{E_1\times E_2, \ell})]$ is a group ring. This definition does not rely on whether $E_1$ and $E_2$ have CM. 

For any positive integer $N$ and $\delta, \phi\in \Z/N\Z$, we define the non-split Cartan subgroup 
\[
\mathcal{C}_{\delta, \phi}(N) =\left\{
\left(\begin{matrix}a+b\phi & b \\ \delta b & a \end{matrix} \right): a, b\in (\Z/N\Z), a^2+ab\phi-\delta b^2\in (\Z/N\Z)^\times
\right\}
\]
and denote 
\[
\mathcal{N}_{\delta, \phi}(N) =\left\langle \mathcal{C}_{\delta, \phi}(N),  \left(\begin{matrix}-1 & 0 \\ \delta & 1 \end{matrix} \right) \right\rangle
\]
for its normalizer.

First, we give a lemma for estimating the size of $\delta(G)$  for the $\ell$-adic Galois representation $\rho_{E_1\times E_2, \ell}$.

\begin{lem}\label{lem:deviation}
Let $E_1/\Q$ and $E_2/\Q$ be CM elliptic curves with CM by $\mathcal{O}_{K_1, f_1}$ and $\mathcal{O}_{K_2, f_2}$, respectively. Let $G=\operatorname{Im}(\rho_{E_1\times E_2, 2})$, and $\delta(G)$ denote its derived subgroup. Then $|\delta(G)|\leq 60$.
\end{lem}
\begin{proof}
Let $K:=K_1K_2$ and set 
\[
H:=\operatorname{Im}\bigl(\rho_{E_1\times E_2, 2}(\Gal(\overline{\Q}/K))\bigr), \qquad M:=\Z_2[G], \qquad M':=\Z_2[H].
\]
Since $[K:\Q]\leq 4$, we have $[G:H]\leq 4$. 

By \cite[Lemma 6.2]{Lo2022}, the $2$-adic Galois  image $H$ is contained in $\mathcal{N}_{\delta, \phi}(2^\infty):=\varprojlim_{n}\mathcal{N}_{\delta, \phi}(2^n)$, where   
\[
(\delta, \phi)\in \{(-2, 1), (-1, 1), 
(-7, 0), (-3, 0), (-1, 0), (-2, 0), (-4, 0)\}
\]
(see also \cite[p.~18]{LozanoRobledo2022}). By \cite[Lemma 5.2]{Lo2022}, the generators of the $\Z_2$-module $\Z_2[\mathcal{N}_{\delta, \phi}(2^\infty)]$ are
\[
N_1:=\left(\begin{matrix}1  & 0 \\ 0 & 1 \end{matrix} \right), \;  N_2:=\left(\begin{matrix}\phi  & 1 \\ \delta & 0 \end{matrix} \right), \;  N_3:=\left(\begin{matrix}-1  & 0 \\ \phi & 1 \end{matrix} \right), \;  N_4:=\left(\begin{matrix}0  & -1 \\ \delta & 0 \end{matrix} \right).
\]
 Hence,  the $\Z_2$-rank of $\Z_2[\mathcal{N}_{\delta, \phi}(2^\infty)]$ is at most  4. Since $M'\leq \Z_2[\mathcal{N}_{\delta, \phi}(2^\infty)]$, $M'$ is free of rank $r:=\operatorname{rank}_{\Z_2}M'\leq 4$, and we obtain 
 \[
|M'/2M'|=2^r.
 \]
 Since $H\subseteq M^\times$, under the following group homomorphisms
\[
H\longrightarrow(M'/2M')^\times
 \longrightarrow(M/2M)^\times,
\]
we obtain that
\[
|\delta(H)|
\leq |(M'/2M')^\times|
\leq 2^r-1
\leq 15.
\]
Finally, since 
\[
[\delta(G):\delta(H)]\leq[G:H]\leq4,
\]
we conclude that
\[
|\delta(G)|
=[\delta(G):\delta(H)]\,|\delta(H)|
\leq4(2^4-1)=60.
\]
This finishes the proof.
\end{proof}

\begin{thm} \label{CM-bound}
Assume GRH for Dedekind zeta functions. Let $E_1/\Q$ and $E_2/\Q$ be CM elliptic curves over $\Q$ with CM by $K_1$ and $K_2$, respectively. Suppose that $E_1$ and $E_2$ are not $\Q$-isogenous. Then there exists a prime number $p\nmid N_{E_1}N_{E_2}$  satisfying $a_{E_1}(p) \neq a_{E_2}(p)$ and
\[p\leq \left(209\log\rad(2N_{E_1}N_{E_2})+5705\right)^2.\]
\end{thm} 
\begin{proof}
By Lemma \ref{lem:deviation}, we have 
$
|\delta(G)| \leq 60.
$
Let $L/\Q$ be the finite Galois extension cut out by the
deviation group, i.e., 
\[
\operatorname{Gal}(L/\Q)\simeq\delta(G) \qquad \text{ with } [L:\Q]\leq 60.
\]
Let $m:=2N_{E_1}N_{E_2}$ and $\tilde{L}=L(\sqrt{m})$. Then $\log \rad(\operatorname{disc} \tilde{L})\leq \log m$ by construction, where $\operatorname{disc} \tilde{L}$ is the absolute discriminant of $\tilde{L}/\Q$. 

Applying \cite[Proposition 2.7 and Table 1]{ChSw2024} with $n_{\tilde{K}}=2\cdot 60=120$, $n_0=\max(72, n_1)=120$, and 
\[
(\bar a,\bar b,\bar c)=(1.755,0.23,6.8)
\]
gives 
\begin{align*}
    p &\le (1.755\cdot(119\log m+120\cdot \log 120)+0.23\cdot 120+6.8)^2\\
    & \leq \left(209\log\rad(2N_{E_1}N_{E_2})+5705\right)^2.
\end{align*}
This finishes the proof.
\end{proof}

\section{The algorithm of Anshel and Goldfeld}\label{sec:classical}
In this section, we outline the classical algorithm of Anshel and Goldfeld \cite{AnsGold} and propose
two minor modifications to ensure that it produces a complete list of elliptic curves satisfying the prescribed conditions. 

Let us first recall some notation. For a large $B\gg 0$, let $\mathcal{Z}^B$ be the set of $L$-functions of elliptic curves $E:=E_{a, b}:y^2=x^3+ax+b$, where $a,b\in\Z$, $\gcd(a^3,b^2)$ is $12$th-power-free, and $\Delta_{a,b}:=4a^3+27b^2\in[B,2B]$. The $12$th-power-free condition is imposed to make sure that each $\Q$-isomorphism class of elliptic curves is represented at most once and that the given Weierstrass equation is minimal at every $p>3$. In particular, the curve $E_{a, b}$ has bad reduction at such primes if and only if $p\mid \Delta_{a, b}$.  Let $k$ and $m$ be integers satisfying
\[k\geq (\log B)^\mu, \quad 1\leq  m\leq (\log B)^\nu,\]
with $\mu,\nu>0$ fixed and independent of $B$. The triple $(B,k,m)$ defines a Fourier projection function 
$F=F_{B,K,m}:\mathcal{Z}^B\to \C^{k+1}$ defined by
\[F(L_E(s))=(a_E(m),a_E(m+1),\ldots,a_E(m+k)),\]
where $a_E(n)$ denotes the $n$-th Dirichlet coefficient of
$L_E(s)$.

We now describe the algorithm for recovering curves from a
prescribed sequence of prime coefficients. Let $B$ be a sufficiently large real  number, $m$ be a fixed integer such that $m\leq (\log B)$, and assume  
\[(\log B)\leq k\leq \sqrt B, \quad C\geq (\log B)/B.\]
Let 
\[\{a(m),a(m+1),\ldots,a(m+k)\}\]
be any fixed vector of rational integers. Anshel and Goldfeld \cite[Theorem 4]{AnsGold} give an algorithm that determines if there exists an elliptic curve $E:y^2=x^3+ax+b$ defined over $\Q$ satisfying the conditions:
\begin{equation}\label{finvcond}
\begin{aligned}
    &a_E(p)=a(p) \quad \text{for all primes }p,\quad m\leq p\leq m+k, \\
    & \ \text{and} \ B\leq \Delta_{a,b}\leq 2B \quad  \text{with} \ \ 0\leq \abs{a},\abs{b}\leq C\cdot B.
\end{aligned}
\end{equation}
The goal of their algorithm is to output a complete list $\mathcal{L}$ of such elliptic curves with running time $O((C\cdot B)^{3/2+\varepsilon})$. 
\begin{thm}\emph{\cite[Theorem 4]{AnsGold}}\label{thm:GA-theorem}
    The cardinality of the set $\mathcal{L}$ consisting of the elliptic curves satisfying the conditions \eqref{finvcond} is $O\left((C\cdot B)^{\frac{3}{2}+\varepsilon}\right)$, where the implied big-$O$ constant  depends at most on $\varepsilon$.
\end{thm}
If the $abc$ conjecture  holds, then for
$C\gg_\varepsilon B^{2+\varepsilon}$, every $L_E(s)\in\mathcal{Z}^B$ admits a Weierstrass model $E:y^2=x^3+ax+b$ with $\abs{a}$, $\abs{b}$ $\leq C\cdot B$. 

We next recall the main steps of the algorithm. For each prime $p\in [m, m+k]$, we denote by $\mathcal{E}_p$ the set of pairs $(a,b)$ modulo $p$, such that $E_{a, b}$ has the prescribed trace $a(p)$ over $\F_p$. The sets are then  combined successively via the Chinese remainder theorem. Let us denote by $N$ the product
\[
    N:=\prod_{m\leq p\leq m+k}p,
\]
and let $k'\leq k$ be the
smallest integer such that
\begin{equation}\label{eq:N}
    N':=\prod_{m\leq p\leq m+k'}p>2C\cdot B.
\end{equation}
The modulus $N'$ is sufficiently large for each residue pair to give at most one integer pair $(a,b)$ satisfying
the bounds in \eqref{finvcond}. By the minimality of $k'$, we have
\[
2CB<N'\leq 2CB(m+k').
\]
By the prime number theorem and taking logarithms, we get
\[
k'\sim\log(CB).
\]
After taking the Chinese Remainder Theorem for primes up to $m+k'$, the algorithm then discards the pairs that do not satisfy the discriminant
condition or whose traces at the remaining primes $m+k'<p\leq m+k$ disagree with the prescribed sequence. \par 
However, the set $\mathcal{L}$ constructed as above may not contain all elliptic curves satisfying \eqref{finvcond}, for the following two reasons. First, by construction, each elliptic curve in $\mathcal{L}$ has good reduction at every prime $p\mid N'$.
Thus, if there is another elliptic curve $E_0$ satisfying
\eqref{finvcond} has bad reduction at one of these
primes, then $E_0\notin\mathcal{L}$. Second, the primes $2$ and $3$ require separate treatment, since the given short Weierstrass equation need not be a minimal integral Weierstrass model at these primes. In particular, the traces at these primes cannot in general be determined from the reduction of the short Weierstrass model modulo $p$.   

\par 
These issues can be addressed as follows. First, if $p=2,3$ are included in the primes, we omit them in the CRT step, and let $k'$ be the smallest integer such that
\begin{equation}\label{eq:N-new}
    N':=\prod_{\max(m-1,3)<p\leq m+k'} p>2C\cdot B.
\end{equation}
We still have $k'\sim \log(CB)$. Observe that, for $p>3$, the pairs $(\alpha, \beta)\in \F_p^2$ which give singular curves are precisely the solutions of
\[4\alpha^3+27\beta^2=0\quad\text{in }\F_p,\]
and they are parametrized by
\[(\alpha,\beta)=(-3r^2,2r^3),\qquad r\in\F_p.\]
There are thus exactly $p$ singular pairs. For each prime $p$
such that $a(p)\in\{-1,0,1\}$, we enlarge $\mathcal{E}_p$
simply by including the singular
pairs with the corresponding $a(p)$. Since we add at most $p$ pairs, the upper bound
\[
|\mathcal{E}_p|\ll_\varepsilon p^{3/2+\varepsilon}
\]
remains unchanged. 

After the CRT step, we check the discriminant and the $12$th-power-free conditions, as well as the
traces at the remaining primes.
In particular, the traces at $p=2,3$,
can be computed using Tate's algorithm.
This ensures that the resulting list $\mathcal{L}$
contains all elliptic curves in the prescribed class
satisfying \eqref{finvcond}. Also, since Tate's algorithm $p=2,3$ takes time polynomial in $\log B$, these modifications do not change the asymptotic complexity.
\par 
Assuming the $abc$ conjecture, choosing $C\gg_\varepsilon B^{2+\varepsilon}$ for the above algorithm gives a running time of $O_\varepsilon(B^{9/2+\varepsilon})$. We remark that we can reduce the running
time to $O_\varepsilon(B^{5/6+\varepsilon})$ for $a\geq0$
and, conditional on the $abc$ conjecture, to
$O_\varepsilon(B^{2+\varepsilon})$ for $a<0$, using the observation in the proof of
Theorem~\ref{thm:main-ab}. We do not pursue this direction further here. We should note however that it is not immediate that checking whether the discriminant is $12$-th power free can be done classically in polynomial time. A classical algorithm testing whether a number $X$ is $12$-th power free is of complexity $\OO(X^{1/12} (\log X)^2)$ \cite[Theorem~3.3(ii)--(iii), p.~62]{Shoup2008}. Alternatively, one might choose to apply Shor's factoring algorithm to this step, which will answer the problem in quantum polynomial time.

\section{A Quantum approach}\label{sec:quantum}
In this section, we will use a  different method to that of Goldfeld and Anshel to determine whether the sequence corresponds to an elliptic curve. Namely, for a positive integer $k$, we search for a global pair $(a, b)$ with $\Delta_{a,b} = 4a^3+27b^2 \in [B, 2B]$, such that the corresponding elliptic curve $E_{a,b}/\mathbb{Q}$ has the prescribed Dirichlet coefficients $a(p_i)$ at
every tested prime $p_i$, $1\leq i\leq k$. As a result, we also partially
answer \cite[Problem~3]{AnsGold}, asked by Anshel and Goldfeld.

\subsection{Preliminaries for the algorithms}

\subsubsection{The CM case} 

In this section, we determine whether the traces $\{a(p_j)\}_{1\leq j\leq k}$ correspond to a CM elliptic curve over $\Q$. 
Recall that there are only thirteen CM  rational $j$-invariants:
\[\{0, 1728, -3375, 8000, -32768, 54000, 287496, -884736, -12288000, 16581375,\]
\[-884736000, -147197952000, -262537412640768000 \}.
\]
Since the discriminant $\Delta_{a,b}\in [B,2B]$ is positive, we have 
\[
j(E_{a, b})-1728=-\frac{6^6\cdot b^2}{\Delta_{a, b}}\le 0.
\]
Therefore, we only need to consider the $j$-invariants
\[J =  \{  0, 1728, -3375, -32768, -884736, -12288000, -884736000,\] 
\[-147197952000, -262537412640768000\}.\] 
Notice that, besides the curves with $j$-invariant equal to $0$ or $1728$, every other elliptic curve only has quadratic twists and these only multiply the discriminant by a sixth power of an integer, hence the sign does not change. 

When $j=1728$, we have $b=0$ and hence
$\Delta_{a,0}=4a^3$. Thus, we have $a>0$. When $j=0$, we have $a=0$ and
$\Delta_{0,b}=27b^2>0$, so no restriction on the sign of $b$ is necessary.

For each $j$-invariant $j \in J$, we fix a short Weierstrass model of a CM elliptic curve over $\mathbb{Q}$ with $j$-invariant $j$. If $j\notin \{0, 1728\}$, assume the short Weierstrass model is \emph{twist-minimal} in the sense that
 \[
 y^2=x^3+ax+b, \qquad (a^3, b^2) \ \ \text{ is }6\text{-powerfree}.
 \]
 For each one of these $7$ models, we compute a sequence of traces $\{a_i(p_j)\}$ of length $k$, where $1\leq i\leq 7$. 
 Then, the quadratic twist $E^d$ of this elliptic curve is of the form 
\[
y^2=x^3+ad^2x+bd^3, \quad d \in \mathbb{Z} \setminus\{0\}.
\]
In particular, the discriminant is equal to $\Delta_{ad^2,bd^3}=d^6\Delta_{a,b}$. Because of the discriminant bound $[B, 2B]$, we get 
\[
\frac{B}{\Delta_{a,b}} \leq d^6\leq \frac{2B}{\Delta_{a,b}}.
\]
For each fixed base model, this bound gives $\OO(B^{1/6})$ possible integers $d$, counting both signs. We use Grover's algorithm \cite{BBHT98, Grover96} to search this range. The oracle marks $d$ if $a_{E^d}(p_j) = a(p_j)$ for every $1 \leq j \leq k$. The search uses $O(B^{1/12})$ oracle calls. Since each call takes $\operatorname{polylog} B$ time and there are seven base models, the total running time is $\OO(B^{1/12}\operatorname{polylog} B)$.

For $j = 1728$, we take $y^2=x^3+x$ as the initial model. Its quartic twists are represented by
\[
E^d: y^2 = x^3 + dx,
\]
with $d$ a non-zero integer. Since $\Delta_{d,0} = 4d^3$, the condition $\Delta_{d,0} \in [B,2B]$ forces $d>0$ and gives
 \[
 \frac{B}{4} \leq d^3 \leq \frac{2B}{4}.
 \]
There are $O(B^{1/3})$ integers $d$ in this range. The oracle marks
$d$ if $a_{E^d}(p_\ell)=a(p_\ell)$ for
every $1\leq\ell\leq k$. Grover's algorithm uses $O(B^{1/6})$ oracle
calls. Since each call takes $\operatorname{polylog} B$ time, the
total running time for $j=1728$ is $O(B^{1/6}\operatorname{polylog} B)$.

Finally, for $j=0$ we take $y^2=x^3+1$ as the initial model. Its sextic
twists are represented by $E^d:y^2=x^3+d$, with $d$ a nonzero integer. Here $\Delta_{0,d}=27d^2$, so the condition
$\Delta_{0,d}\in[B,2B]$ gives
\[
\frac{B}{27}\leq d^2\leq\frac{2B}{27}.
\]
Counting both signs for $d$, there are $O(B^{1/2})$ integers $d$ in this
range. The oracle computes and compares
the $k$ traces as above. Grover's algorithm therefore uses
$O(B^{1/4})$ oracle calls, giving a running time of
$O(B^{1/4}\operatorname{polylog} B)$ for $j=0$.

In conclusion,  the total running time for the CM search over all nine
$j$-invariants in $J$ is $O(B^{1/4}\operatorname{polylog} B)$.

\begin{prop}
    As long as $k > \left(209 \log\rad(2B)+5705\right)^2$, if the search outputs a CM elliptic curve, then this is unique.
\end{prop}
\begin{proof}
This follows immediately from Theorem~\ref{CM-bound} and the assumption $\Delta_{a, b}\in [B, 2B]$. 
\end{proof}

\subsubsection{Search bounds}
\noindent
For a sufficiently large integer $B$, the following lemma gives an upper bound for the pairs $(a, b)$ with $E_{a, b}$ the corresponding elliptic curve.
\begin{lem}\label{lem:box-ab}
Let $E_{a,b}: y^2 = x^3 + ax + b$ with $a,b \in \Z$. Assume
$\Delta_{a,b} := 4a^3 + 27b^2 \in [B,2B]$.

\begin{enumerate}
  \item If $a \geq 0$, then unconditionally
        \[
        0 \leq a \leq A_{\max} := \left\lfloor \Bigl(\tfrac{B}{2}\Bigr)^{1/3} \right\rfloor,
        \qquad
        |b| \leq B_{\max} := \left\lfloor \Bigl(\tfrac{2B}{27}\Bigr)^{1/2} \right\rfloor.
        \]
  \item If $a < 0$, then, conditional on the $abc$ conjecture, for every
        $\varepsilon > 0$
        \[
        |a| \leq K_a(\varepsilon) B^{2+\varepsilon},
        \qquad
        |b| \leq K_b(\varepsilon) B^{3+\varepsilon},
        \]
        where the  constants $K_a(\varepsilon)$ and $K_b(\varepsilon)$ are explicit and computable.
\end{enumerate}
\end{lem}

\begin{proof}
The statement (1) follows immediately from
$4a^3 \leq \Delta_{a,b} \leq 2B$ and $27b^2 \leq \Delta_{a,b} \leq 2B$. For (2), we use the \emph{modified Szpiro conjecture}, which is equivalent to the
$abc$ conjecture \cite[Conjecture 4]{Oes88}:  for every $E/\mathbb{Q}$ and minimal invariants $c^{\min}_4, c^{\min}_6$,
\[
\max\bigl(|c^{\min}_4|^3, |c^{\min}_6|^2\bigr) \leq K({\varepsilon}) N_{E}^{6+\varepsilon},
\]
for some explicit constant $K(\varepsilon)$, which can be conjecturally obtained from \cite[Conjecture 4]{Baker2004} (see the version stated in \cite[Conjecture 1.2]{LaSh2012}) and \cite[Proposition 11.5]{Silverman2009}. 
For our $E_{a,b}$ we have $c_4 = -48a$ and $c_6 = -864b$. Since our model is integral, there is a positive integer $u$ with
$c_4 = u^4 c_4^{\min}$ and $c_6 = u^6 c_6^{\min}$. 
Therefore, 
\[\begin{aligned}
\max(|c_4|^3,|c_6|^2)
&=u^{12}\max\left(
|c_4^{\min}|^3,
|c_6^{\min}|^2
\right)  \\ 
&\le K(\varepsilon)u^{12}N_{E_{a, b}}^{6+\varepsilon} \le K(\varepsilon) u^{12}|\Delta_{E_{a, b}}^{\min}|^{6+\varepsilon} \\ 
&=\frac{K(\varepsilon) |\Delta_{E_{a, b}}|^{6+\varepsilon}}{u^{60+12\varepsilon}}\le K(\varepsilon)|\Delta_{E_{a, b}}|^{6+\varepsilon}.
\end{aligned}
\]
Since $|\Delta_{E_{a, b}}|=16|\Delta_{a, b}|$, we  derive that 
\[
|48a|^3\leq K(\varepsilon)(16B)^{6+\varepsilon}, \qquad |864b|^2
\leq K(\varepsilon)(32B)^{6+\varepsilon}.
\]
Solving the inequalities gives
\[
\begin{aligned}
|a| &\leq \frac{K(\varepsilon)^{1/3}}{48}(16B)^{2+\varepsilon/3}
     = \frac{16}{3}\,16^{\varepsilon/3}
       K(\varepsilon)^{1/3}B^{2+\varepsilon/3}, \\
|b| &\leq \frac{K(\varepsilon)^{1/2}}{864}(32B)^{3+\varepsilon/2}
     = \frac{1024}{27}\,32^{\varepsilon/2}
       K(\varepsilon)^{1/2}B^{3+\varepsilon/2}.
\end{aligned}
\]
From this, the lemma follows.
\end{proof}

\begin{rem}
    By fixing $\varepsilon>0$, we can assume $K_a(\varepsilon), K_b(\varepsilon)=O(1)$. 
However, the explicit bounds obtained for these constants
can be extremely large, as we shall demonstrate below.
    
   By \cite[Conjecture 4]{Baker2004} and the inequality $x^n/n!\leq e^x$ with $n=\omega(abc)$ and $x=\varepsilon/2\cdot \log R$, one gets that for any $\varepsilon>0$, 
    \[
    \max(|a|, |b|, |c|) <\frac{6}{5} \frac{R(\log R)^{\omega(abc)}}{\omega(abc)!} \leq \frac{6}{5} R^{1+\varepsilon/2}\cdot \left(\frac{2}{\varepsilon }\right)^{\omega(abc)}= \frac{6}{5} R^{1+\varepsilon}\cdot \prod_{p\mid abc}\frac{2}{\varepsilon p^{\varepsilon/2}},
    \]
    where $(a, b,c)$ is a standard triple in the $abc$ conjecture, $\omega(abc)$ is the number of prime factors of $abc$, and $R:=\rad(abc)$. Let $K'(\varepsilon)= \frac{6}{5} \prod_{p\mid abc}\frac{2}{\varepsilon p^{\varepsilon/2}}$. Note that 
    \begin{align*}
    \log \prod_{p\mid abc}\frac{2}{\varepsilon p^{\varepsilon/2}}&=\sum_{p\mid abc} (\log(2/\varepsilon)-(\varepsilon/2)\log p)\\
    & \leq \sum_{\substack{p\mid abc\\ \log p\leq \frac{2}{\varepsilon}\log(2/\varepsilon)}} (\log(2/\varepsilon)-(\varepsilon/2)\log p) \leq \left(\frac{2}{\varepsilon}\right)^{2/\varepsilon-1}
    \end{align*}
    Therefore,     \begin{equation}\label{eq:K-epsilon-bound}
    K'(\varepsilon)\leq \frac{6}{5} \exp\Bigl(\Bigl(\frac{2}{\varepsilon}\Bigr)^{2/\varepsilon-1} \Bigr).
    \end{equation}
    On the other hand, from the proof of  \cite[Proposition 11.5 (b), p.259]{Silverman2009} and \cite[Exercise 8.21, p.266]{Silverman2009}, we have 
    \[
    H:=\max\{|c_4^\min|^3, |c_6^\min|^2\} \leq K'(\varepsilon) \left(\gcd(|c_4^\min|^3, |c_6^\min|^2) R_E\right)^{1+\varepsilon}.
    \]
    where 
    \[
    R_E:=\rad\left(\frac{(c_4^\min)^3}{\gcd((c_4^\min)^3, (c_6^\min)^2)}\cdot  \frac{(c_6^\min)^2}{\gcd((c_4^\min)^3, (c_6^\min)^2)}\cdot \frac{(1728\Delta_E^\min)}{\gcd((c_4^\min)^3, (c_6^\min)^2)} \right).
    \]
   
    We claim that \[
    \gcd((c_4^\min)^3, (c_6^\min)^2)R_E\leq C_0 |c^\min_4 c^\min_6 N_E|
    \]
    for some absolute constant $C_0>1$.
   
Assume $p\geq 5$. By minimality, we have  
    \[
    v_p(\gcd((c_4^\min)^3, (c_6^\min)^2))\leq v_p(c_4^\min)+v_p(c_6^\min)+1.
    \]
  If $p\mid \gcd(c_4^\min, c_6^\min)$, then $p$ is a prime of additive reduction, hence $v_p(N_E)\geq 2$. This implies  
   \[
   v_p(\gcd(c_4^\min, c_6^\min)R_E)\leq v_p(c_4^\min)+v_p(c_6^\min)+2\leq v_p(C_0 |c^\min_4 c^\min_6 N_E|). 
   \]
   If $p\nmid \gcd(c_4^\min, c_6^\min)$ and $p\mid R_E$, then \[
   v_p(\gcd((c_4^\min)^3, (c_6^\min)^2)R_E)=v_p(R_E)= 1 \leq v_p(C_0 |c^\min_4 c^\min_6 N_E|). 
   \]
   The claim follows. 
    
    Since $|c_4^\min\cdot  c_6^\min|\leq H^{1/2+1/3}=H^{5/6}$, we obtain 
    \[
    H^{(1-5\varepsilon)/6}\leq K'(\varepsilon) (C_0N_E)^{1+\varepsilon} \Longrightarrow  H\leq
K'(\varepsilon)^{\frac{6}{1-5\varepsilon}}
(C_0N_E)^{\frac{6+6\varepsilon}{1-5\varepsilon}}.
    \]

Replacing $\varepsilon$ by $\frac{\varepsilon}{36+5\varepsilon}$ shows 
\[
H\leq
C_0^{6+\varepsilon}
K'\Bigl(\frac{\varepsilon}{36+5\varepsilon}\Bigr)^{
6+5\varepsilon/6}
N_E^{6+\varepsilon},
\]
Combining with \eqref{eq:K-epsilon-bound} gives
\begin{align*}
    K(\varepsilon)
\leq 
C_0^{6+\varepsilon}
\Bigl(\frac {6}{5}\Bigr)^{6+5\varepsilon/6}\cdot
\exp\Bigl(
\frac{\varepsilon}{12}
\Bigl(10+\frac{72}{\varepsilon}\Bigr)^{
10+72/\varepsilon}
\Bigr).
\end{align*}
For example, if we take $\varepsilon=1$, then $K(1)$ can be as  large as $C_0^7\exp(10^{156}).$ 
\end{rem}
 The following lemma will be used in the proof of Proposition~\ref{prop:unique-ab}. 
\begin{lem}\label{lem:inert}
Assume GRH for Dedekind zeta functions and let $K$ be a CM  field with class number 1. Then for every 
$x>e^{16}$, we have 
\[
\#\{p \leq x : p \ \text{inert in } K\}\geq \frac{1}{3}\frac{x}{\log x}. 
\]
\end{lem}
\begin{proof}
Note that $|\Delta_K|\leq 163$. 
By \cite[Corollary 1]{GreMol2019}, for all $x>e$, 
\[
  \left|\#\{p \leq x : p \ \text{inert in } K\}
-\tfrac{1}{2}\int_2^x \frac{d u}{\log u}\right|  \leq  \sqrt{x}\left(\frac{\log(163)}{4\pi}+\frac{3\log(163)}{2}+ \frac{\log x}{8\pi}+ \frac{1}{4\pi}+6 \right).
\]
Hence, 
\begin{align*}
    \left|\#\{p \leq x : p \ \text{inert in } K\}-\frac{1}{2}\frac{x}{\log x}\right|
& \leq \frac{x}{(\log x)^2}+\\
&   \sqrt{x}\left(\frac{\log(163)}{4\pi}+\frac{3\log(163)}{2}+ \frac{\log x}{8\pi}+ \frac{1}{4\pi}+6 \right)
\end{align*}
which implies that
\begin{align*}
   \#\{p \leq x : p \ \text{inert in } K\}
& \geq \frac{1}{2}\frac{x}{\log x}-\frac{x}{(\log x)^2}-\\
&   \sqrt{x}\left(\frac{\log(163)}{4\pi}+\frac{3\log(163)}{2}+ \frac{\log x}{8\pi}+ \frac{1}{4\pi}+6 \right).
\end{align*}
Since $\frac{\log 163}{4\pi}+\frac{3\log 163}{2}+\frac{1}{4\pi}+6=14.1255\ldots<14.13$, we have
\begin{align*}
\#\{p\le x:\ p \text{ inert in } K\}
&\ge \frac{1}{2}\frac{x}{\log x}-\frac{x}{(\log x)^2}
 -\sqrt{x}\left(\frac{\log 163}{4\pi}+\frac{3\log 163}{2}+\frac{\log x}{8\pi}+\frac{1}{4\pi}+6\right)\\
&= \frac{x(\log x-2)}{2(\log x)^2}-\frac{\sqrt{x}\,\log x}{8\pi}
 -\sqrt{x}\left(\frac{\log 163}{4\pi}+\frac{3\log 163}{2}+\frac{1}{4\pi}+6\right)\\
&\ge \frac{x(\log x-2)}{2(\log x)^2}-\frac{\sqrt{x}\,\log x}{8\pi}-14.13\sqrt{x}.
\end{align*}
Since
\[
\frac{x(\log x-2)}{2(\log x)^2}-\frac{x}{3\log x}=\frac{x(\log x-6)}{6(\log x)^2},
\]
we obtain, with $t=\log x$,
\[
\#\{p\le x:\ p \text{ inert in } K\}-\frac{x}{3\log x}\ \ge\ \sqrt{x}\,h(t),
\qquad
h(t):=\frac{e^{t/2}(t-6)}{6t^2}-\frac{t}{8\pi}-14.13 .
\]
Let $f(t)=e^{t/2}(t-6)/t^2$. Then
\[
f'(t)=\frac{e^{t/2}\,(t^2-8t+24)}{2t^3}=\frac{e^{t/2}\bigl((t-4)^2+8\bigr)}{2t^3}>0 .
\]
For $t\ge 6$ both $e^{t/2}/t^3$ and $(t-4)^2+8$ are positive and increasing,
so $f'(t)/6$ is increasing, and for $t\ge 6$
\[
h'(t)=\frac{f'(t)}{6}-\frac{1}{8\pi}\ \ge\ \frac{f'(6)}{6}-\frac{1}{8\pi}>0.
\]
Hence $h$ is increasing on $[6,\infty)$.

Now, we observe that $h(15.43)=0.0543\ldots>0$ whereas $h(15.42) < 0$; therefore
\[
\#\{p\le x:\ p \text{ inert in } K\}\ge \frac{x}{3\log x} \quad \text{for all } x \ge e^{15.43}.
\]
In particular, this holds for all $x > e^{16}$.
\end{proof}

\subsection{A Quantum algorithm for computing the pair $(a,b)$}
\label{subsec:QAlg-ab}
In this section we search directly for a global pair $(a,b)$ that corresponds to an elliptic curve $E_{a,b}/\mathbb{Q}$, with the right Frobenius traces $a(p_i)$ for all $1 \leq i \leq k$. 

The section is organized as
follows: we first bound the search space (Lemma~\ref{lem:box-ab}), then prove that the
pair we are searching for is essentially unique (Proposition~\ref{prop:unique-ab}), then
bound the cost of one Grover oracle call (Lemma~\ref{lem:oracle-ab}), and conclude with
the total complexity (Theorem~\ref{thm:main-ab}).

For a given $B$, let $n= \lceil \log_2 B \rceil$ so that $B$ is of order $2^n$. The primes
$p_1 < \dots < p_k$ and the traces $\{a(p_i)\}_{1 \leq i \leq k}$ are as in \eqref{eq:k-string}, $k \sim \mathrm{poly}\log(B)$, and $\ell_i := \lceil \log_2 p_i \rceil$.
We treat separately the cases $a \geq 0$ and $a < 0$.

We encode the two cases in Lemma \ref{lem:box-ab} as follows. For $a \geq 0$ we have
$0 \leq a \leq A_{\max}$ and $|b| \leq B_{\max}$, and we set
\[n_a := \lceil \log_2(A_{\max}) \rceil +1 = \OO(n) \ \ \text{and} \ \ 
n_b := \lceil \log_2(B_{\max}) \rceil  +2 = \OO(n)\] 
so that the number of input qubits is 
\begin{equation}\label{eq:defn'-a>0}
    n' := n_a + n_b = \OO(n).
\end{equation}
The extra qubit in $n_a$ covers the endpoint $a = A_{\max}$, and the two extra qubits in $n_b$ cover the endpoint and the sign of $b$.

For $a < 0$ and a fixed $\varepsilon$, Lemma~\ref{lem:box-ab} gives
$|a| \leq K_a(\varepsilon) B^{2+\varepsilon}$ and $|b| \leq K_b(\varepsilon) B^{3+\varepsilon}$. Since $a$ is negative, we encode $|a|$ and we set 
$$n_a \coloneqq \lceil \log_2 (K_a(\varepsilon)B^{2+\varepsilon}) \rceil + 1 = \OO(n) \ \ \text{and} \ \ 
n_b \coloneqq \lceil \log_2 (K_b(\varepsilon)B^{3+\varepsilon}) \rceil +2 = \OO(n),$$ 
so again
\begin{equation}\label{eq:defn'-a<0}
n' = n_a+n_b= \OO(n).
\end{equation}

We call a pair $(a,b) \in \Z^2$ \emph{admissible} if
\[
\Delta_{a,b} \in [B,2B]
\qquad \text{and} \qquad
p_i^4 \nmid a \ \text{ or } \ p_i^6 \nmid b \quad \text{for every } 1 \leq i \leq k;
\]
the second condition states that the model $E_{a,b}$ is minimal at every tested
prime $p_i > 3$. 

For an admissible pair and for each $i$ with $p_i > 3$, define
\[
c_i(a,b) :=
\begin{cases}
a_{E_{a,b}}(p_i) & \text{if } \Delta_{a,b} \not\equiv 0 \pmod{p_i},\\[2pt]
0 & \text{if } \Delta_{a,b} \equiv 0 \pmod{p_i} \text{ and } p_i \mid a,\\[2pt]
\pm 1 & \text{if } \Delta_{a,b} \equiv 0 \pmod{p_i} \text{ and } p_i \nmid a,
\end{cases}
\]
where in the first case the trace is computed by Schoof's algorithm, and in the
singular cases the reduced curve has a cusp (additive reduction, coefficient $0$)
or a node (multiplicative reduction), with sign $+1$ or $-1$ according as the
tangent slopes at the node lie in $\F_{p_i}$ or not, i.e.\ according as
$-2ab$ is or is not a square modulo $p_i$ \cite[Ch.~III, Prop.~1.4 and Exer.~3.5]{Silverman2009}. Since $E_{a,b}$ is minimal at $p_i >3$,
in every case $c_i(a,b) = a_{E_{a,b}}(p_i)$ is the $p_i$-th Dirichlet coefficient
of $L(s, E_{a,b})$. 

For an admissible pair $(a,b)$ and a tested prime $p = p_i \in \{2, 3\}$, apply Tate's algorithm at $p$ to the integral Weierstrass equation $E_{a,b}$ with coefficients $(0, 0, 0, a, b)$. Let $W_p$ denote the resulting Weierstrass equation minimal at $p$ \cite[\S~3.2, p.~65]{Cremona1997}. Let $\widetilde W_p$ be the projective plane cubic curve obtained by reducing
$W_p$ modulo $p$. We define
\[
c_i(a,b):= 
\begin{cases}
    3 - \#\widetilde{W_2}(\mathbb{F}_2), & \text{if } p_i = 2, \\
    4 - \#\widetilde{W_3}(\mathbb{F}_3), & \text{if } p_i = 3.
\end{cases}
\]
The count includes the point at infinity and, when the cubic is singular, its singular point. Therefore, $c_i(a,b) = a_{E_{a,b}}(p_i)$ for both good and bad reduction.

Let $\mathcal P:=\{p_1,\ldots,p_k\}$ be the set of tested primes. For any statement $S$, its inverson bracket $[\,S\,] \in \{0,1\}$ equals $1$ if $S$ is true and $0$ otherwise. We define the oracle
\begin{equation}\label{eq:match-ab}
\phi(a,b) = \phi_{\mathcal{P}}(a,b) :=  
\begin{cases}
    \displaystyle\bigwedge_{i=1}^{k}
      \bigl[c_i(a,b)=a(p_i)\bigr],
      & \text{if $(a,b)$ is admissible},\\[4pt]
    0, & \text{otherwise}.
\end{cases}
\end{equation}
Observe that $\phi(a,b) = 1$ if and only if $(a,b)$ is admissible and the Dirichlet
coefficients of $L(s,E_{a,b})$ agree with the prescribed data at every tested
prime, including the primes of bad reduction.

Let $B \geq 2$, and suppose that the set
$\{p_1, \dots, p_k\}$ contains all primes
\[
p \leq X_B := \max\Bigl\{ \bigl(894 \log (2^{11} B^2) + 5705\bigr)^2,\;
(2\log B)^5 \Bigr\}.
\]
This holds in particular if $p_1, \dots, p_k$ are the first $k$ primes and
$k \geq \pi(X_B)$. 
Note that there exists an absolute constant $B_0>0$ such that $X_B=(2\log B)^5$ for all $B\geq B_0$. Hence, by the prime
number theorem, $\pi(X_B) \sim (2\log B)^5/(5\log\log B)$, so $k$ remains
polylogarithmic in $B$.

\begin{prop}[Uniqueness up to isogeny]\label{prop:unique-ab}
Fix $\mathcal{P}$ as above. Assume GRH for Dedekind zeta functions and symmetric power $L$-functions of elliptic curves over $\Q$. Then, all pairs $(a,b) \in \Z^2$  corresponding  to short
Weierstrass models $E_{a,b}: y^2 = x^3 + ax + b$ with $\Delta_{a,b} \in [B,2B]$ and
satisfying $\phi_{\mathcal{P}}(a,b) = 1$ correspond to elliptic curves $E_{a,b}/\Q$ lying in a
single $\Q$-isogeny class. 
\end{prop}

\begin{proof}
Let $(a,b) \neq (a',b')$ both satisfy $\phi_{\mathcal{P}} = 1$, with associated curves $E := E_{a,b}$
and $E' := E_{a',b'}$. Suppose, for the sake of contradiction, that $E$ and $E'$ are not
$\Q$-isogenous. Since $\Delta_{a,b},\Delta_{a',b'}\in[B,2B]$, the absolute
values of the discriminants of the corresponding Weierstrass models are bounded above by $16\cdot 2B$.   Consequently, $N_E, N_{E'} \leq 32B$ and $\rad(2 N_E N_{E'}) \leq 2 N_E N_{E'} \leq 2^{11} B^2$.

If both $E$ and $E'$ are non-CM, Theorem~\ref{thrm-qisog} provides a prime
\[
p \leq \bigl(482 \log \rad(2 N_E N_{E'}) + 2880\bigr)^2 \leq
\bigl(482 \log (2^{11} B^2) + 2880\bigr)^2 \leq X_B
\]
of good reduction for both curves
with $a_E(p) \neq a_{E'}(p)$. By assumption $p = p_i$ for some $i$. Since $p_i$ is of
good reduction for both curves, we have $\Delta_{a,b} \not\equiv 0$ and
$\Delta_{a',b'} \not\equiv 0 \pmod{p_i}$, so \eqref{eq:match-ab} forces
$a_E(p_i) = a(p_i) = a_{E'}(p_i)$, a contradiction.

If both $E$ and $E'$ have CM, Theorem~\ref{CM-bound} provides such a distinguishing
prime $p \leq \left(209\log (2B^2)+5705\right)^2 \leq X_B$ within our prime set,
and the same argument applies.

Suppose finally that exactly one of the two curves has CM, say $E'$, with CM by an
order in the imaginary quadratic field $K$; since $j(E') \in \Q$, the field $K$ is one
of the nine imaginary quadratic fields of class number one, so $|\Delta_K| \leq 163$.
Set $x := (2 \log B)^5 \leq X_B$.  

If $B\geq e^{(e^{3.086}/2)}$, then $x \geq e^{15.43}$, and
Lemma~\ref{lem:inert} gives
\[
\#\{p\le x:\ p \text{ inert in } K\}\ \geq\ \frac{x}{3\log x}.
\]
Moreover, the number of primes that are of bad reduction for $E$ or for $E'$ is at most $2\log_2(32B)\leq 4\log(32B)$, since the primes of bad reduction of a curve divide its conductor, an integer $N$ has at most $\log_2 N$ distinct prime factors, and $N_E, N_{E'} \leq 32B$. Hence there are at least
$$x/(3\log x) - 4\log(32B) -2 > 0 \ \ \text{primes } 5 \leq p_i \leq x$$ 
that are inert in $K$ and of good reduction for both curves, and every prime $5 \leq p \leq x \leq X_B$ belongs to
$\{p_1, \dots, p_k\}$ by hypothesis. 

For each such prime, the reduction of $E'$ at
$p_i$ is supersingular, so $a_{E'}(p_i) = 0$ by Deuring's criterion (see, e.g. \cite[Ch.~13, Thm.~12]{Lang87}); then
\eqref{eq:match-ab} applied to $(a',b')$ implies $a(p_i) = 0$, and applied to $(a,b)$
gives $a_E(p_i) = a(p_i) = 0$. Hence 
\[
\pi_{E,0}(x) \;\geq\; \frac{x}{3\log x} - 4\log(32B) -2.
\]
On the other hand, since $E$ is non-CM and $N_E\leq 32B$,
Theorem~\ref{thm:L-T bound} with $t=0$ yields, for
$2\leq x\leq 32B$,
\[
\pi_{E,0}(x) \leq 2c_0x^{3/4}\frac{\log (32B)}{\log x}+2\log (32B). 
\]
Comparing the two bounds for $\pi_{E,0}(x)$ we should have 
\[
\frac{x}{3\log x} - 4\log(32B) -2>2c_0x^{3/4}\frac{\log (32B)}{\log x}+2\log (32B)
\]
for all 
\[
x>\max\{(12c_0\log(32 B))^4, (30\log (32B)+12)^2\}.
\]
Since $x:=(2\log B)^5$, this implies 
\[
B>\exp(\max\{4, 2048 c_0^4\}).
\]
This contradiction rules out the mixed case. We conclude that $E$ and $E'$ are $\Q$-isogenous. 
\end{proof}

Recall that $\mathcal{P}:=\{p_1, \cdots, p_k\}$ and $\phi_{\mathcal{P}}(a, b)$ is  defined in \eqref{eq:match-ab}.  Let $E_1, \ldots E_s$ with $s\leq 8$ be the representative of the distinct $\Q$-isomorphism classes of elliptic curves from Proposition~\ref{prop:unique-ab} with minimal discriminants $\Delta_{E_i}^\min$ for some $1\le i\le s$. The following lemma give an estimate for the number of possible models that can be generated from the quantum algorithm.  The number  crucially depends on the growth of $\Delta^\min_{E_i}$ with respect to $B$. 

\begin{lem}\label{lem:Models}
Define
    \[
\mathcal{M}_{\mathcal{P}}=\{(a, b)\in \Z^2: \Delta_{a, b}\in[B, 2B], \phi_{\mathcal{P}}(a, b)=1\}.
    \]
    For each of the $s$-many representatives $E_i$ defined right above, assume $|\Delta^\min_{E_i}|\asymp B^{a_i}$ for some $a_i\in [0, 1]$. If $a_1=\cdots a_s=1$, then 
\[
\#\mathcal{M}_{\mathcal{P}}=O(1).
\]
Otherwise, we have 
\[
\#\mathcal{M}_{\mathcal{P}}\asymp \max_{1\leq i\leq s}\left(\frac{B^{\frac{1-a_i}{12}}}{\log\log B}\right).
\]
\end{lem}

\begin{proof}
   Take $(a, b)\in \mathcal{M}_{\mathcal{P}}$, and assume without loss of generality that it lies in the isomorphism class $E_1$. Let $E_{a, b}$ be the corresponding elliptic curve. Then, there exists an integer $m\in \Z$ such that
   \[
   \Delta_{a, b}=m^{12}|\Delta^\min_{E_1}|/16\in[B, 2B].
   \]
   Hence, 
   \[
   m\in \mathcal{I}_1:=\left[(16B/|\Delta^\min_{E_1}|)^{1/12}, (32B/|\Delta^\min_{E_1}|)^{1/12}\right].
   \]

   Since the model $E_{a, b}$ is required to be minimal at every $p\in\mathcal P\setminus\{2,3\}$, we must have
$\gcd(m,P)=1$, where
$
P:=\prod_{\substack{p\in\mathcal P\\p>3}}p.
$
Thus, 
\[
\#\mathcal{M}_{\mathcal{P}}=\sum_{1\leq i\leq s}\#\{m\in \mathcal{I}_i \cap \Z: \gcd(m, P)=1\}.
\]
By the fundamental lemma of the sieve and Mertens'
theorem,
\[
\begin{aligned}
\#\{m\in\mathcal I_i\cap\Z:\gcd(m,P)=1\}
&\asymp |\mathcal I_i|
\prod_{3<p\leq X_B}\left(1-\frac1p\right)\\
&\asymp\frac{B^{(1-a_i)/12}}{\log\log B}.
\end{aligned}
\]
If  $a_i=1$, then the upper bound  is  $O(1)$.

If $|\Delta^\min_{E_i}|\asymp B^{a_i}$ for all $i$, then $|\mathcal{I}_i|\asymp B^{(1-a_i)/12}$. Assume $a_1=\cdots a_s=1$, the bound is trivial. Otherwise, 
\[
\#\mathcal{M}_{\mathcal{P}}\asymp \sum_{1\leq i\leq s}\frac{B^{(1-a_i)/12}}{\log\log B}.
\] 
The result follows since $s\leq 8$.    
\end{proof}

\begin{rem}\label{rem:Crypto}
For cryptographic purposes, the discriminant should be ``close to minimal''. In the terminology of Lemma~\ref{lem:Models}, this means $a_1=\dots=a_s=1$, that is, $|\Delta^{\min}_{E_i}|\asymp B$ for every $i$,
so that $\#\mathcal{M}_{\mathcal P}=O(1)$; this is the normalization of
\cite[\S3]{AnsGold}, where the model is made canonical by minimizing $4a^3+27b^2$. 

If instead $|\Delta^{\min}_{E_i}|\asymp B^{a_i}$ with $a_i<1$ for some $i$, then a
classical exhaustive search over the boxes of Lemma~\ref{lem:box-ab} for
$\Delta_{a,b}\in[2^j,2^{j+1}]$, $j=0,1,2,\dots$, finds a model of $E_i$ in time
polynomial in $|\Delta^{\min}_{E_i}|$ (conditionally on the $abc$ conjecture when
$a<0$); by the argument of Proposition~\ref{prop:unique-ab}, which only uses
$N_E\leq 32B$, this model lies in the $\Q$-isogeny class of $E_i$. In particular, if
$|\Delta^{\min}_{E_i}|=(\log B)^{O(1)}$, for instance $O(1)$, this takes time
polynomial in $\log B$. Since the trace vector depends only on the $\Q$-isogeny
class, such a model already inverts $F$, and the vector offers no security.
\end{rem}

\begin{lem}[Oracle cost]\label{lem:oracle-ab}
The function $\phi$ of \eqref{eq:match-ab} can be implemented as a phase oracle
$U_\phi : \ket{a}\ket{b} \mapsto (-1)^{\phi(a,b)}\ket{a}\ket{b}$ on
\[
n_{\mathrm{total}}
= n' + \OO\!\Bigl(\sum_{i=1}^{k}\ell_i\Bigr)
+ k + 1 + \OO(\operatorname{polylog} B).
\]
qubits, where the $O(\operatorname{polylog} B)$ ancillas are restored to $\ket{0}$ after each
call, with gate cost per call
\[
T_O = O(\mathrm{poly}\log B), \ \ \text{where for } a < 0 \text{ the implied constant depends on } \varepsilon.
\]
\end{lem}

\begin{proof}
We prepare the $n'$-qubit input register in the uniform superposition over
the encodings of all integer pairs $(a,b)$ in the relevant search box of
Lemma~\ref{lem:box-ab}.

For each $i$ we allocate a register of $\OO(\ell_i)$ qubits, initialized to zero,
to store the coefficient $a_{E_{a,b}}(p_i)$. We compute $c_i(a,b)$ for every pair $(a,b)$ in the search space and the pairs that are not admissible are discarded by the final $AND$ of the oracle.

If $p_i \in \{2, 3\}$, we apply Tate's algorithm at $p_i$ to the integral equation $E_{a,b}$ to obtain $W_{p_i}$ (\cite[\S~3.2, p.~65]{Cremona1997}). We then compute $c_i(a,b) = p_i + 1 - \# \widetilde W_{p_i}(\mathbb{F}_{p_i})$ and compare it reversibly with $a(p_i)$. For these two fixed primes, this process takes polynomial time in $\log B$, and the point counting requires at most nine evaluations of the reduced affine Weierstrass equation. We test all $(x,y) \in \mathbb{F}_{p_i}^2$ (four pairs for $p_i=2$ and nine pairs for $p_i=3$) and add one for the point at infinity).

For each tested prime $p_i > 3$, we compute $a\bmod p_i$ and
$b\bmod p_i$ in temporary registers, preserving the input registers
$\ket{a}\ket{b}$. If the reduction modulo $p_i$ is nonsingular, Schoof's
algorithm~\cite{Schoof95} computes its Frobenius trace using $O(\ell_i^8)$
bit operations. With fast arithmetic for the elementary operations, this improves to $\OO(\ell_i^{5+\varepsilon})$ \cite[Chapter 1, \S1.2]{CE}. Since $\ell_i = \OO (\log B)$, either bound is polynomial in $\log B$, so the choice does not affect the asymptotic complexity.

Now, by standard reversible simulation~\cite[\S3]{Shor}, these computations,
consisting of the modular reductions followed by Schoof's algorithm
for each $i$, can be implemented by reversible quantum circuits using
$O(\operatorname{polylog}B)$ elementary gates and ancillary qubits in total. For each $i$, this gives a reversible quantum circuit $U_{\mathrm{Sch},i}$
which, when the reduction modulo $p_i$ is nonsingular, acts as
\[
U_{\mathrm{Sch},i} :
\ket{a}\ket{b}\ket{0}
\longmapsto
\ket{a}\ket{b}\ket{a_{E_{a,b}}(p_i)},
\]
returning the work ancillas to $\ket{0}$, so they can be reused across $i$.

Computing $\Delta_{a,b}\bmod p_i$ using the already computed residues
$a\bmod p_i$ and $b\bmod p_i$ costs $\OO(\ell_i^2)$ additional gates. If $\Delta_{a,b}\not\equiv 0 \pmod{p_i}$, the circuit computes
$a_{E_{a,b}}(p_i)$ via $U_{\mathrm{Sch},i}$. If
$\Delta_{a,b}\equiv 0 \pmod{p_i}$, the reduced curve is singular and the
circuit computes the local coefficient $c_i(a,b)$ directly: it outputs $0$ if
$p_i\mid a$, and otherwise outputs $+1$ or $-1$ according as $-2ab$ is or is
not a quadratic residue modulo $p_i$ (see e.g. \cite[II, pp.58-59]{Milne2006} (one modular exponentiation via Euler's
criterion, $O(\ell_i^3)$ gates). The resulting coefficient is then compared
reversibly with the prescribed value $a(p_i)$.

The admissibility conditions in \eqref{eq:match-ab}, namely the discriminant
bound $\Delta_{a,b}\in[B,2B]$ and the minimality condition
$p_i^4\nmid a$ or $p_i^6\nmid b$ for every tested prime, are implemented
reversibly using integer comparison and divisibility tests, with the results stored in $k+1$ admissibility qubits, therefore contributing only
polynomially many gates in $\log B$ and are not affecting the overall
asymptotic complexity.

The comparison
$[\,c_i(a,b)=a(p_i)\,]$ costs $O(\ell_i)$ gates. The $k$-fold AND of the coefficient comparison results and the admissibility test results  costs $O(k)$ gates using $O(\log k)$ depth. The phase flip on the result qubit
costs $O(1)$. Uncomputing all intermediate registers doubles the cost.
Therefore,
\[
T_O
=
O(\mathrm{poly}\log B),
\]
using $\ell_i=O(\log B)$ (since $p_i\le\sqrt B$) and
$k=\mathrm{poly}\log(B)$.
The qubit count is $n'$ input qubits,
$\OO(\sum_i\ell_i)$ coefficient qubits, $k$ comparison qubits, one result qubit,
and $\OO(\operatorname{polylog} B)$ work qubits.
\end{proof}

\begin{thm}\label{thm:main-ab}
Assume the hypotheses of Proposition~\ref{prop:unique-ab}. Given the coefficients $\{a(p_i)\}_{1 \leq i \leq k}$, there is a quantum algorithm which decides whether there exists a pair $(a,b) \in \Z^2$ satisfying the conditions of \eqref{eq:match-ab}, with $a\geq 0$ in time 
$O\bigl(B^{5/12}\operatorname{poly}\log B\bigr)$. Also, assuming the $abc$ conjecture, the algorithm decides whether there exists such a pair
with $a<0$ in time
$O\bigl(B^{1+\varepsilon}\bigr)$. Consequently, running both searches decides the problem in time
$O(B^{1+\varepsilon})$, conditional on the $abc$ conjecture. In both cases the algorithm has bounded error probability \footnote{As is standard for quantum algorithms, the output is correct except
with probability at most a fixed constant $\delta < 1/2$, which can be made
smaller than any prescribed $2^{-m}$ by $O(m)$ independent repetitions; the
final quantum measurement is inherently probabilistic. Here, a returned pair is always correct since it can be verified classically. Only the report that no pair exists can be wrong.}  and, whenever a matching pair exists, outputs one.
\end{thm}

\begin{proof}
Let $M$ denote the number of pairs marked by the oracle $\phi$. If $M \geq 1$, the
Boyer--Brassard--H{\o}yer--Tapp variant of Grover's algorithm
\cite{Grover96,BBHT98}, which does not require prior knowledge of $M$, uses $O\bigl(\sqrt{2^{n'}/M}\bigr)$
oracle calls and returns a marked pair with constant probability. Therefore the number of oracle calls is $\OO \bigl(\sqrt{2^{n'}}\bigr)$.

After measurement, we obtain a candidate $(a,b)$ and verify it classically by
checking the admissibility conditions and recomputing the coefficient
$c_{E_{a,b}}(p_i)$ for every tested prime $p_i$. At primes of good reduction this
is done using Schoof's algorithm, while at primes of bad reduction the coefficient
is computed using the local reduction test appearing in the definition of
$c_i(a,b)$. The total verification time is
\[
O\bigl(k(\log B)^{5+\varepsilon}\bigr)
=
\mathrm{poly}\log(B).
\]
If verification succeeds, we output $(a,b)$. We perform a total of $O(\sqrt{2^{n'}})$ oracle calls, reporting that no pair exists if no candidate passes verification.

Each oracle call costs
\[
T_O=O(\mathrm{poly}\log B)
\]
by Lemma~\ref{lem:oracle-ab}. For $a\geq0$, given \eqref{eq:defn'-a>0}, we have
\[
2^{n'} = \OO(B^{5/6}),
\]
and hence the total running time is
\[
O\bigl(B^{5/12}\,\mathrm{poly}\log B\bigr).
\]
For $a<0$, given \eqref{eq:defn'-a<0} for $\varepsilon$ fixed, we obtain
\[
2^{n'}=\OO (B^{5+2\varepsilon}),
\]
resulting to total running time
\[
O\bigl(B^{5/2+\varepsilon}\bigr).
\]
However, an elementary observation allows us to improve the running time for the case $a<0$, by using the
discriminant condition to restrict the possible values of $b$ for
each fixed $a$. Indeed, since $a<0$, the condition
$B\leq 4a^3+27b^2\leq 2B$ gives
\[
\sqrt{\frac{4|a|^3+B}{27}}
\leq |b| \leq
\sqrt{\frac{4|a|^3+2B}{27}},
\]
in particular,
\[
0 \leq \sqrt{\frac{4|a|^3+2B}{27}}-\sqrt{\frac{4|a|^3+B}{27}} =\frac{B}{\sqrt{27}\bigl(\sqrt{4|a|^3+2B}+\sqrt{4|a|^3+B}\bigr)} <\frac{B}{4\sqrt{27}\,|a|^{3/2}}.
\]
It follows that if $|a|\geq B^{2/3}$ then the interval
$\Big[\sqrt{\frac{4|a|^3+B}{27}},\sqrt{\frac{4|a|^3+2B}{27}}\Big]$ contains at most one integer, so there is at most one $b$ \emph{up to sign} satisfying the discriminant condition.
If such $b$ exists, then we must have
$|b|=m(a)$, where $m(a):=\Bigl\lceil\sqrt{\frac{4|a|^3+B}{27}}\Bigr\rceil$. The lower bound
$27m(a)^2\geq 4|a|^3+B$ holds by construction. Thus both choices
$b=\pm m(a)$ satisfy the discriminant condition if and only if
\[
27m(a)^2\leq 4|a|^3+2B.
\]
In this range we therefore search over $|a|$ and one bit
$s\in\{0,1\}$ for the sign of $b$. For each input, we compute $m(a)$,
apply the phase oracle $U_\phi$ to the pair $(a,(-1)^s m(a))$, and
uncompute $m(a)$. Under the $abc$ conjecture, Lemma~\ref{lem:box-ab}
gives $|a|\leq K_a(\varepsilon)B^{2+\varepsilon}$. Thus $m(a)$ can
be computed by integer square-root arithmetic on $\OO(\log B)$-bit
integers, and the time per oracle call remains $\OO(\mathrm{poly}\log B)$.

Counting both signs, there are at most $2K_a(\varepsilon)B^{2+\varepsilon}$ choices of $(|a|,s)$ in this range. Hence, for fixed $\varepsilon$, Grover's algorithm uses $\OO(B^{1+\varepsilon/2})$ oracle calls.
Multiplying by the time per oracle call, we obtain a running time of
$\OO(B^{1+\varepsilon/2} \mathrm{poly} \log B)$
for the range $|a| \geq B^{2/3}$.

Now suppose that $0 < |a| < B^{2/3}$. Then $|a|^3 < B^2$ and the upper bound on $|b|$ gives
\[
|b| \leq \sqrt{\frac{4|a|^3+2B}{27}} < \sqrt{\frac{4B^2+2B}{27}} < B.
\]
There are at most $B^{2/3}$ possible values of $a$ in this range and,
since $-B<b<B$, at most $2B-1$ possible integer values of $b$.
Hence the number of pairs $(a,b)$ to be searched is $\OO(B^{5/3})$.
Grover's algorithm therefore uses $\OO(B^{5/6})$ oracle calls.
Multiplying by the time per oracle call gives a running time of
$\OO\bigl(B^{5/6}\,\mathrm{poly}\log B\bigr)$ for the range $0<|a|<B^{2/3}$. Therefore, running both searches for both $a \geq 0$ and $a <0$,
decides the problem in time $\OO(B^{1+\varepsilon})$,
conditional on the $abc$ conjecture.
\end{proof}

\begin{rem}\label{rem:structural}
A single pair $(a,b)$ that passes the classical verification gives an elliptic
curve $E_{a,b}/\mathbb{Q}$ with $\Delta_{a,b}\in[B,2B]$ and the prescribed
coefficients, however, the returned model need not minimize
$4a^3+27b^2$ (see Lemma~\ref{lem:Models} and Remark~\ref{rem:Crypto}).
\end{rem}

\section{Concluding remarks}
In this paper, we have studied two problems concerning
the cryptographic applications of $L$-functions associated
to elliptic curves: the number of traces needed to
determine an elliptic curve up to isogeny and the
construction of such a curve from these traces. We have refined the number-theoretic and algorithmic aspects of the work of Anshel and Goldfeld, and developed a quantum algorithm that significantly reduces the
computational cost of inversion. \par 
The classical algorithm of Anshel and Goldfeld \cite[Theorem~4]{AnsGold}, discussed in Section~3, runs in time
$O\bigl((CB)^{3/2+\varepsilon}\bigr)$ and is guaranteed to
determine $F^{-1}$ only when $C\gg B^{2+\varepsilon}$, assuming the $abc$ conjecture. In this case, the complexity bound becomes $O\bigl(B^{9/2+\varepsilon}\bigr)$. As shown in Theorem~\ref{thm:main-ab}, our quantum algorithm decides the same inversion problem in time $O\bigl(B^{5/12}\mathrm{poly}\log B\bigr)$ for $a \geq 0$ without assuming the
$abc$ conjecture, and $O(B^{1+\varepsilon})$ for $a<0$ assuming the $abc$ conjecture. Moreover, the quantum algorithm certifies its output since the returned pair is verified
classically. \par Our algorithms do not run in polynomial time and to the best of our knowledge there is no existing algorithm that solves $F^{-1}$ in quantum polynomial time, thereby suggesting that the construction of Anshel and Goldfeld could have potential applications in post-quantum cryptography.

\section*{Acknowledgements} The authors would like to thank the Max Planck Institute for Mathematics in Bonn for their hospitality and support during the period in which part of this work was carried out. The first author is supported by the European Union's Horizon Europe Framework Programme (HORIZON) under the ERA Chair scheme “QUEST” with Grant Agreement No. 101087126. The second author was partially supported by ERC Advanced Grant 101054336 and Germany’s 
Excellence Strategy grant EXC-2047/1 - 390685813.

\subsection*{Declaration of AI use}
ChatGPT was used for proofreading. In the process of proofreading, it suggested simplified proofs of Lemmas~\ref{lem:box-ab}
and~\ref{lem:inert}. Each author independently reviewed the suggestions, and we jointly evaluated and incorporated them where deemed correct and appropriate. We take full responsibility for the content of this work.

\def\MR#1{\unskip}
\bibliographystyle{amsplain}
\bibliography{references}
\end{document}